\documentclass{amsart}
\usepackage{amssymb,amsmath}
\usepackage{mathrsfs,comment}
\usepackage[usenames,dvipsnames]{color}
\usepackage[normalem]{ulem}
\usepackage{url}
\usepackage{tikz}
\usepackage{tikz-cd}
\usepackage{enumerate}
\usepackage{hyperref}  
\usepackage{cleveref}
\usepackage{microtype}
\usepackage{mathtools}
\hypersetup{%
  bookmarksnumbered=true,%
  colorlinks=true,%
  linkcolor=blue,%
  citecolor=blue,%
  filecolor=blue,%
  menucolor=blue,%
  urlcolor=blue,%
  pdfnewwindow=true,%
  pdfstartview=FitBH}

\def\makeautorefname#1#2{\expandafter\def\csname#1autorefname\endcsname{#2}}
\def\equationautorefname~#1\null{(#1)\null}
\makeautorefname{footnote}{footnote}%
\makeautorefname{item}{item}%
\makeautorefname{figure}{Figure}%
\makeautorefname{table}{Table}%
\makeautorefname{part}{Part}%
\makeautorefname{appendix}{Appendix}%
\makeautorefname{chapter}{Chapter}%
\makeautorefname{section}{Section}%
\makeautorefname{subsection}{Section}%
\makeautorefname{subsubsection}{Section}%
\makeautorefname{theorem}{Theorem}%
\makeautorefname{example}{Example}%
\makeautorefname{corollary}{Corollary}%
\makeautorefname{lemma}{Lemma}%
\makeautorefname{prop}{Proposition}%
\makeautorefname{pro}{Property}
\makeautorefname{conj}{Conjecture}%
\makeautorefname{definition}{Definition}%
\makeautorefname{notn}{Notation}
\makeautorefname{notns}{Notations}
\makeautorefname{rem}{Remark}%
\makeautorefname{quest}{Question}%
\makeautorefname{exmp}{Example}%
\makeautorefname{ax}{Axiom}%
\makeautorefname{claim}{Claim}%
\makeautorefname{ass}{Assumption}%
\makeautorefname{asss}{Assumptions}%
\makeautorefname{con}{Construction}%
\makeautorefname{prob}{Problem}%
\makeautorefname{warn}{Warning}%
\makeautorefname{obs}{Observation}%
\makeautorefname{conv}{Convention}%

\newtheorem{theorem}{Theorem}[section]
\newtheorem{corollary}{Corollary}[section]
\newtheorem{prop}{Proposition}[section]
\newtheorem{lemma}{Lemma}[section]

\theoremstyle{definition}
\newtheorem{definition}{Definition}[section]
\newtheorem{example}{Example}[section]

\newtheorem{quest}{Question}[section]
\newtheorem{rem}{Remark}[section]

\makeatletter
\let\c@obs=\c@theorem
\let\c@example=\c@theorem
\let\c@corollary=\c@theorem
\let\c@prop=\c@theorem
\let\c@lemma=\c@theorem
\let\c@problem=\c@theorem
\let\c@con=\c@theorem
\let\c@conj=\c@theorem
\let\c@definition=\c@theorem
\let\c@notn=\c@theorem
\let\c@notns=\c@theorem
\let\c@exmp=\c@theorem
\let\c@ax=\c@theorem
\let\c@pro=\c@theorem
\let\c@ass=\c@theorem
\let\c@warn=\c@theorem
\let\c@rem=\c@theorem
\let\c@sch=\c@theorem
\let\c@equation=\c@theorem
\let\c@quest=\c@theorem
\numberwithin{equation}{section}
\makeatother

\usepackage[textsize=scriptsize]{todonotes}

\providecommand{\CC}{\mathbb C}

\providecommand{\LL}{\mathbb L}
\providecommand{\NN}{\mathbb N}

\providecommand{\RR}{\mathbb R}
\providecommand{\ZZ}{\mathbb Z}

\providecommand{\tensor}{\otimes}

\DeclareMathOperator{\tor}{Tor}

\renewcommand{\hom}{\operatorname{Hom}}

\DeclarePairedDelimiter{\paren}{\lparen}{\rparen}
\DeclarePairedDelimiter{\brk}{\lbrack}{\rbrack}

\DeclarePairedDelimiter{\abs}{\lvert}{\rvert}

\providecommand{\ul}{\underline}
\providecommand{\eps}{\varepsilon}

\providecommand{\ii}{\item}

\providecommand{\inv}{^{-1}}
\providecommand{\vocab}[1]{{\normalfont\textbf{#1}}}
\newcommand{\too}{\longrightarrow}
\newcommand{\ot}{\leftarrow}
\newcommand{\oot}{\longleftarrow}

\newcommand{\otni}{\hookleftarrow}

\newcommand{\FinSet}{\mathsf{FinSet}}
\newcommand{\Ch}{\mathsf{Ch}}
\newcommand{\Top}{\mathsf{Top}}
\newcommand{\Ab}{\mathsf{Ab}}
\newcommand{\sAb}{\mathsf{sAb}}
\newcommand{\Mack}{\mathsf{Mack}}
\newcommand{\sMack}{\mathsf{sMack}}
\newcommand{\simp}{\mathsf{s}}
\newcommand{\tMack}{\mathsf{tMack}}
\newcommand{\hsMack}{\mathsf{hsMack}}
\newcommand{\htMack}{\mathsf{htMack}}
\newcommand{\TopCMon}{\mathsf{TopCMon}}
\newcommand{\pimack}{\underline\pi}

\newcommand{\Spn}{\mathsf{Span}}
\newcommand{\curly}[1]{\mathscr{#1}}

\newcommand{\Epre}{\mathbb E^{\text{pre}}}
\newcommand{\Npre}{\mathbb N^{\text{pre}}}

\newcommand{\pre}{^{\mathrm{pre}}}
\newcommand{\gp}{^{\mathrm{gp}}}
\newcommand{\spanhom}[2]{[#1,#2]}
\newcommand{\id}{\operatorname{id}}
\newcommand{\boxprod}{\mathbin{\square}}
\newcommand{\boxL}{\mathbin{\square}^\LL}
\newcommand{\Sgp}{S\gp}
\newcommand{\Sing}{S}

\title{Topological Mackey Functors and Box Products}

\author{Aditya Pahuja}

\begin{document}

\begin{abstract}
In \cite{KMZ26}, a new description of Mackey functors is given,
which generalizes to define topological Mackey functors
as algebras over a certain monad $\Npre$.
We show that topological Mackey functors for a finite group $G$
can alternatively be defined as product-preserving functors
from the span category of finite $G$-sets
to grouplike commutative topological monoids,
generalizing a standard definition of Mackey functors.
Then, we adapt the singular-realization adjunction
to show that the homotopy categories
of topological and simplicial Mackey functors are equivalent,
which allows for a comparison with chain complexes
via the Dold--Kan correspondence.
Finally, the simplicial box product of \cite{BGHL19}
and the aforementioned equivalence
are used to construct a symmetric monoidal product
on the homotopy category of topological Mackey functors.
\end{abstract}

\maketitle

\tableofcontents

\section{Introduction}
\label{sec:intro}

Mackey functors are fundamental algebraic objects
in representation theory and equivariant homotopy theory,
as they capture data that arises naturally whenever
there are spaces equipped with some group action.
For example, they play the role of abelian groups
in equivariant stable homotopy theory,
as the equivariant analogs of homotopy groups
are best expressed as Mackey functors.
Mackey functors were introduced by Andreas Dress in
\cite{Dress73} as a formalization of common operations
in the representation theory of finite groups,
and they were defined as follows:
\begin{definition}[Mackey functor]
    \label{def:mackey-functor-classical}
    Let $G$ be a finite group. A \vocab{Mackey functor} $M$
    is a pair consisting of a
    contravariant functor $M^*$ and a covariant functor $M_*$,
    both from the category $\FinSet_G$ of finite left $G$-sets
    to the category $\Ab$ of abelian groups, such that
    \begin{enumerate}[(i)]
        \ii $M_*$ and $M^*$ have the same object functions, denoted by $M$;
	\ii $M(X\amalg Y) = M(X)\times M(Y)$
	for all finite $G$-sets $X$ and $Y$; and
	\ii for any pullback diagram as on the left,
	the diagram on the right commutes;
	this is known as the Beck--Chevalley condition.
	\begin{equation}
	    \label{eq:wxyz-pb}
	    \begin{tikzcd}
		W\arrow[r,"\delta"]\arrow[d,"\gamma"]&X\arrow[d,"\alpha"]\\
		Y\arrow[r,"\beta"]&Z
	    \end{tikzcd}
	    \qquad\qquad
	    \begin{tikzcd}
		M(W)\arrow[r,"\delta_*"]
		&M(X)\\
		M(Y)\arrow[u,"\gamma^*",swap]\arrow[r,"\beta_*"]
		&M(Z)\arrow[u,"\alpha^*",swap]
	    \end{tikzcd}
	\end{equation}
    \end{enumerate}
\end{definition}

Condition (iii) is an abstraction of the
\emph{Mackey decomposition formula}, which says that
if $H$ and $K$ are subgroups of a finite group $G$
and $(\rho,V)$ is a representation of $H$, then
\begin{equation*}
    \operatorname{Res}^G_K\operatorname{Ind}^G_H(\rho)
    \cong \bigoplus_{x\in[H\backslash G/K]}
    \operatorname{Ind}^K_{x\inv Hx\cap K} (\rho\circ c_x)
\end{equation*}
where $c_x(g) = xgx\inv$ is conjugation by $x$
and the direct sum runs over a set of representatives
of the double cosets $HxK$.

A notion of \vocab{topological Mackey functor} was defined in
a similar axiomatic fashion in \cite{KMZ26}.
This was a fortuitous topological generalization of Mackey functors.
Much earlier, in \cite{BGHL19}, simplicial Mackey functors
were used algebraically as a tool for the construction of
a version of twisted Hochschild homology,
with no thought of expanding the category of Mackey functors. We show
here that the homotopy categories of topological Mackey functors and
simplicial Mackey functors are equivalent. We also prove an equivariant
variant of the Dold--Kan theorem: the homotopy categories of simplical
Mackey functors and of chain complexes of Mackey functors are
equivalent. Using these equivalences, we study the box product on these
three versions of the homotopy category of (generalized) Mackey functors.

Here is an outline of the paper in more detail.
\Cref{sec:mackey} reviews classical Mackey functors, notably
their description via the span category,
and the construction and some properties of the box product.
The highlight of \Cref{sec:top-mackey} the following proposition,
which shows that topological Mackey functors have
an analogous characterization via spans:
\setcounter{section}{3}
\setcounter{prop}{3}
\begin{prop}
    Let $\TopCMon$ be the category of
    grouplike commutative topological monoids,
    with continuous homomorphisms as the morphisms.
    The category $\tMack_G$ of topological Mackey functors
    is equivalent to the category of
    product-preserving functors from $\Spn_G$ to $\TopCMon$.
\end{prop}
We also describe why the box product construction of \Cref{sec:mackey}
does not seem to naively extend to this setting.

In \Cref{sec:simp-mackey}, we define the singular simplicial Mackey functor
$\Sgp M$ of a topological Mackey functor $M$ such that
for a finite $G$-set $X$, $\Sgp M(X)$ is equal to
the degreewise group completion of the singular simplicial monoid $S(M(X))$,
and, in the other direction, we associate to
a singular simplicial Mackey functor $A$
the topological Mackey functor $\abs A$
given by geometric realization at each finite $G$-set.
Using results on group completions of simplicial commutative monoids
from \cite{SSV16}, we prove the following theorem,
which implies the aforementioned equivalence between the homotopy categories
of topological Mackey functors and simplicial Mackey functors.
\setcounter{section}{4}
\setcounter{prop}{2}
\begin{theorem}
    For any topological Mackey functor $M$,
    there are natural weak equivalences of topological commutative monoids
    \begin{equation*}
	M(X)\ot \abs{\Sing(M(X))} \to \abs{\Sgp M(X)}
    \end{equation*}
    and for any simplicial Mackey functor $A$,
    there is a natural weak equivalence of simplicial abelian groups
    \begin{equation*}
	A(X) \to \Sgp\abs{A}(X),
    \end{equation*}
    for all finite $G$-sets $X$.
\end{theorem}
Together with the Dold--Kan correspondence,
this implies that the homotopy category of topological Mackey functors
is equivalent to the connective derived category
of Mackey functors (\Cref{coro:htmack-equiv-derived-mack-G}),
which is computationally easier to work with.

Finally, in \Cref{sec:box},
we show that the generalization of the box product
to simplicial Mackey functors described in \cite{BGHL19}
descends to a symmetric monoidal product on
the homotopy category of topological Mackey functors
(\Cref{prop:box-L-is-sym-mon}).
The Dold--Kan correspondence provides the following relationship
between the classical and homotopical box products
in \Cref{thm:pin-boxprod-discrete}:

\setcounter{section}{5}
\setcounter{prop}{5}

\begin{theorem}
    For Mackey functors $M_1$ and $M_2$, $\pimack_n(DM_1\boxtimes DM_2)$
    is isomorphic to the $n$th left derived functor
    of $M_1\boxprod -\colon\Mack_G\to\Mack_G$,
    evaluated at $M_2$. In particular,
    \begin{equation*}
	\pimack_0(DM_1\boxtimes DM_2)\cong M_1\boxprod M_2.
    \end{equation*}
\end{theorem}
Here, $DM_i$ is the topological Mackey functor for which
$DM_i(X)$ is the discrete abelian group $M_i(X)$, and
$\boxprod$ and $\boxtimes$ are the classical and homotopical box products.

\setcounter{section}{1} 
\section{Mackey functors and the box product}
\label{sec:mackey}

While \Cref{def:mackey-functor-classical}
is a perfectly good definition of a Mackey functor,
the numerous axioms make it somewhat cumbersome
to work with abstractly. We now give a more conceptual definition.

\begin{definition}[Span category]
    \label{def:span-cat}
    A \vocab{span} from the finite $G$-set $X$ to the finite $G$-set $Y$
    is a pair of $G$-maps $p\colon A\to X$ and $q\colon A\to Y$
    out of a finite $G$-set $A$, which we write as
    $X\ot A\to Y$ (typically omitting the labels of the morphisms).
    Denote by $\spanhom XY$ 
    the set of equivalence classes of spans between $X$ and $Y$,
    where two spans $X\ot A_1\to Y$ and $X\ot A_2\to Y$ are equivalent if
    there is an isomorphism $\varphi\colon A_1\to A_2$ such that the diagram
    \begin{equation*}
	\begin{tikzcd}[row sep=0.5em, column sep=3em]
	    &A_1\arrow[dl]\arrow[dr]\arrow[dd]\\
	    X&&Y\\
	     &A_2\arrow[ul]\arrow[ur]
	\end{tikzcd}
    \end{equation*}
    commutes.
    We define the composition of spans by
    \begin{gather*}
	\circ\colon\spanhom YZ\times\spanhom XY\to \spanhom XZ\\
	(Y \ot B\overset q\to Z)\circ(X\overset p\ot A\to Y)\mapsto
	(X\overset{p\circ i}\oot A\times_Y B\overset{q\circ j}\too Z)
    \end{gather*}
    where $A\times_YB$ is the pullback
    \begin{equation*}
	\begin{tikzcd}
	    A\times_YB\arrow[r,"i"]\arrow[d,"j"]&A\arrow[d]\\
	    B\arrow[r]&Y
	\end{tikzcd}
    \end{equation*}
    This composition is well-defined since pullbacks are unique
    up to unique isomorphism.
\end{definition}

\begin{prop}
    \label{prop:span-cat-is-cat}
    Composition of spans is associative and unital.
    Therefore, we can define the \vocab{span category} $\Spn_G$,
    whose objects are the finite $G$-sets
    and whose morphisms are $\hom_{\Spn_G}(X,Y) = [X,Y]$.
\end{prop}

\begin{proof}
    The identity morphism on an object $X$
    is represented by the span
    \begin{equation*}
	\eps_X = (X\overset{\id_X}\oot X\overset{\id_X}\too X).
    \end{equation*}
    Let
    \begin{equation*}
        \alpha = (W\ot A\to X),\quad
	\beta = (X\ot B\to Y),\quad
	\gamma = (Y\ot C\to Z)
    \end{equation*}
    be three spans; we want to show that
    $\gamma\circ(\beta\circ\alpha) = (\gamma\circ\beta)\circ\alpha$.
    This follows from the pasting lemma for pullbacks
    in the diagram below, in which all three of the squares
    are pullbacks.
    \begin{equation*}
        \begin{tikzcd}
	    P\arrow[r]\arrow[d] & B\times_Y C\arrow[r]\arrow[d] & C\arrow[d]\\
	    A\times_X B\arrow[r]\arrow[d] & B\arrow[r]\arrow[d] & Y\\
	    A\arrow[r] & X
        \end{tikzcd}
    \end{equation*}
\end{proof}

Using this construction, Mackey functors admit a very elegant description:

\begin{definition}[Mackey functor]
    \label{def:mackey-functor}
    A \vocab{Mackey functor} is a product-preserving functor
    $M\colon \Spn_G\to\Ab$. A morphism of Mackey functors
    is a natural transformation of the functors.
\end{definition}

To understand what product-preserving functors on $\Spn_G$ look like
we must understand what products in $\Spn_G$ look like.

\begin{prop}
    \label{prop:span-cat-prods}
    The product of two finite $G$-sets $X$ and $Y$
    in $\Spn_G$ is their disjoint union $X\amalg Y$ with projections
    $X\amalg Y\to X$ and $X\amalg Y\to Y$ being
    \begin{equation*}
	X\amalg Y \otni X\overset{\id_X}\too X,\qquad
	X\amalg Y \otni Y\overset{\id_Y}\too Y.
    \end{equation*}
\end{prop}

\begin{proof}
    We show that for any other finite $G$-set $A$ and morphisms
    \begin{equation*}
	\alpha = (A \overset p\oot X' \overset q\too X),\qquad
	\beta = (A \overset r\oot Y' \overset s\too Y)
    \end{equation*}
    from $A$ to $X$ and $Y$,
    \begin{equation*}
	\varphi = (A\overset{p\amalg r}\oot X'\amalg Y'
	\overset{q\amalg s}\too X\amalg Y)
    \end{equation*}
    is the unique morphism $A\to X\amalg Y$ making the diagram
    \begin{equation*}
	\begin{tikzcd}
	&A\arrow[ld,"\alpha",swap]\arrow[dr,"\beta"]
	    \arrow[dashed,d,"\varphi"]&\\
	    X&X\amalg Y\arrow[l,"\operatorname{pr}_X",swap]
	    \arrow[r,"\operatorname{pr}_Y"]& Y
	\end{tikzcd}
    \end{equation*}
    commute.
    To verify that $\varphi$ makes this diagram commute,
    we note that
    \begin{equation*}
	(X'\amalg Y')\times_{X\amalg Y}X \cong X'\times_X X\cong X'
    \end{equation*}
    (using that pullbacks in $\FinSet_G$ are computed as fibered products)
    and that this isomorphism induces an isomorphism of spans
    $\alpha = \operatorname{pr}_X\circ\varphi$,
    and similarly $\beta = \operatorname{pr}_Y\circ\varphi$.
    To see that $\varphi$ is the unique such morphism,
    suppose
    \begin{equation*}
	\psi = (A\ot B\overset g\to X\amalg Y)
    \end{equation*}
    makes the diagram commute as well;
    the injectivity of the inclusions of $X$ and $Y$ into $X\amalg Y$
    implies that $g\inv(X)$ and $g\inv(Y)$
    are respectively isomorphic to $X'$ and $Y'$,
    so that $B$ is isomorphic to $X'\amalg Y'$;
    this isomorphism demonstrates that $\varphi$ and $\psi$
    are isomorphic spans, hence represent
    the same morphism in $\hom_{\Spn_G}(A,X\amalg Y)$.
\end{proof}

Since $\Spn_G$ is self-dual (the set of morphisms
from $X$ to $Y$ of the opposite category is $[Y,X]$,
but a span from $Y$ to $X$ is the same as a span from $X$ to $Y$),
$X\amalg Y$ is also the coproduct of $X$ and $Y$ in $\Spn_G$.

We give a sketch for how to show that \Cref{def:mackey-functor-classical}
and \Cref{def:mackey-functor} describe the same data
by describing the object-level constructions.
We will first show how to go from the latter definition to the former.
Let $M\colon\Spn_G\to\Ab$ be a product-preserving functor.
\begin{enumerate}[(i)]
    \ii $\FinSet_G$ embeds covariantly into $\Spn_G$
    by sending $f\colon X\to Y$ to
    \begin{equation*}
	\rho_f = (X\overset{\id_X}\oot X\overset f\to Y)
    \end{equation*}
    and contravariantly by sending $f$ to
    \begin{equation*}
	\lambda_f = (Y\overset{f}\ot X\overset{\id_X}\too X).
    \end{equation*}
    Composing $M$ with these embeddings
    respectively gives us $M_*$ and $M^*$.
    \ii Since $M$ is product-preserving
    and the product of objects in $\Spn_G$ is their disjoint union,
    $M(X\amalg Y) = M(X)\times M(Y)$ by definition.
    \ii Any span $\omega = (X\overset f\ot A\overset g\to Y)$
    is the composition of the spans $\lambda_f$ and $\rho_g$ so
    \begin{equation*}
	M(\omega) = M(\rho_g)\circ M(\lambda_f) = M_*(g)\circ M^*(f).
    \end{equation*}
    For a pullback diagram as in \eqref{eq:wxyz-pb},
    \begin{align*}
	M^*(\alpha)\circ M_*(\beta)
	&= M(\lambda_\alpha\circ\rho_\beta)\\
	&= M(Y\overset\gamma\ot W \overset \delta\to X)
	= M(\rho_\delta\circ\lambda_\gamma) = M_*(\delta)\circ M^*(\gamma)
    \end{align*}
    where the second equality is because of the pullback
    in the definition of span composition.
\end{enumerate}

Therefore, a product-preserving functor $\Spn_G\to\Ab$
determines a Mackey functor in the sense of Definition 1.1.
Similarly, in the other direction, given a Mackey functor $M$,
one can define a functor on $\Spn_G$
where $M_*$ describes the image of $M$ on $\rho_\beta$
and $M^*$ describes the image of $M$ on $\lambda_\alpha$,
and these classes of morphisms together generate all possible morphisms
as in (iii) in the list above.

Since a Mackey functor is product-preserving
and each finite $G$-set uniquely decomposes as
the disjoint union of transitive $G$-sets,
namely its orbits under the $G$-action,
a Mackey functor can be specified by describing its behavior
on the full subcategory of transitive $G$-sets.
The full subcategory of $\FinSet_G$
whose objects are the $G$-sets of the form
$G/H$ for some subgroup $H$ of $G$ with $G$-action by left multiplication,
called the \vocab{orbit category} $\curly O_G$,
is a skeleton for the subcategory of transitive $G$-sets,
so in effect a Mackey functor is determined by
its behavior on the orbit category.
Furthermore, as in (iii) above, to specify the behavior of a Mackey functor
on morphisms of $\Spn_G$ it suffices to describe
the behavior on $\lambda_f$ and $\rho_f$, i.e., on
the two embeddings of $\FinSet_G$ into $\Spn_G$.
This can be helpful for doing computations,
such as describing explicit examples of Mackey functors,
since one only needs to specify the objects associated with orbits
and morphisms associated with the two embeddings of $\FinSet_G$ into $\Spn_G$,
and then check that the Beck--Chevalley diagram commutes.

\begin{example}[constant Mackey functor]
    \label{ex:constant-mackey-functor}
    For each abelian group $A$, there is the
    \vocab{constant Mackey functor} $\ul A$,
    which for $H\le G$ has $\ul A(G/H) = A$.
    For a map of $G$-sets $f\colon G/K\to G/H$,
    let $\ul A^*(f) = \ul A(\lambda_f)\colon A\to A$ be the identity
    and $\ul A_*(f) = \ul A(\rho_f)\colon A\to A$ be multiplication by
    $\abs H/\abs K$; this is an integer because $K$ must be
    conjugate to a subgroup of $H$.
    To check that this is a Mackey functor, we have to show that
    for $J,K\le H$ and the pullback diagram
    \begin{equation}\label{eq:double-coset-pullback}
	\begin{tikzcd}
	    \coprod_{x\in[J\backslash H/K]} G/J\cap xKx\inv
	    \arrow[r]\arrow[d]& G/J\arrow[d]\\
	    G/K\arrow[r]& G/H
	\end{tikzcd}
    \end{equation}
    the diagram below commutes.
    \begin{equation*}
	\begin{tikzcd}[column sep = 12em]
	    \prod_{x\in[J\backslash H/K]} A
	    \arrow[r,"\sum_{x\in[J\backslash H/K]}a_x\abs{J:J\cap xKx\inv}"]
	    & A\\
	    A\arrow[u,"\Delta",swap]
	    \arrow[r,"\cdot \brk{H:K}"]& A\arrow[u,"\id",swap]
	\end{tikzcd}
    \end{equation*}
    The vertical maps are given by $\ul A^*$,
    so $\Delta$ is the diagonal map, and
    the horizontal maps are given by $\ul A_*$, so we need to check that
    \begin{equation*}
	\sum_{x\in[J\backslash H/K]}[J:J\cap xKx\inv]
	= [H:K],
    \end{equation*}
    which is true because the addends on the left-hand side
    are each equal to the number of left cosets of $K$
    in the double coset $JxK$,
    so the sum over a set of representatives of $J\backslash H/K$
    exactly gives the number of cosets of $K$ in $H$.
\end{example}

\begin{example}
    \label{ex:representable}
    For a finite $G$-set $X$, the functor $B_X = (\hom_{\Spn_G}(X,-))^{\gp}$,
    defined by group completion of $\hom_{\Spn_G}(X,-)$,
    is a Mackey functor: the hom sets of $\Spn_G$
    can be made commutative monoids by
    \begin{equation*}
	(X\ot A\to Y) + (X\ot B \to Y) = (X\ot A\amalg B\to Y),
    \end{equation*}
    with the maps of the sum induced by the coproduct,
    so the functor is valued in abelian groups,
    and $B_X$ is product-preserving because
    \begin{equation*}
	\hom_{\Spn_G}(X,A\amalg B)\cong
	\hom_{\Spn_G}(X,A)\times\hom_{\Spn_G}(X,B)
    \end{equation*}
    (recalling that $A\amalg B$ is the product of $A$ and $B$ in $\Spn_G$)
    and group completion is product-preserving.
    When $X = *$ is a point and $H\le G$ is a subgroup,
    $B_*(G/H)$ is isomorphic to the \vocab{Burnside ring} of $H$.
    This is the ring whose underlying additive group
    is the group completion of the commutative monoid of finite
    $H$-sets up to isomorphism, with addition given by disjoint union
    and multiplication given by the Cartesian product of $H$-sets.
    For this reason, we call $B_*$ the \vocab{Burnside Mackey functor},
    and we typically denote it by $A_G$.
\end{example}

\begin{rem}
    \label{rmk:burnside-cat}
    When working solely with classical Mackey functors,
    it is often better to work with the \vocab{Burnside category} of $G$,
    $\curly B_G$, whose objects are again the finite $G$-sets,
    and whose hom groups $\hom_{\curly B_G}(X,Y)$ are the group completions
    of $\hom_{\Spn_G}(X,Y)$. With this structure,
    $\curly B_G$ is an additive category,
    and Mackey functors can be characterized as additive functors
    $\curly B_G\to\Ab$. Thus, for example, the Mackey functors of
    \Cref{ex:representable} are exactly the representable ones.
    For our purposes, the additive structure of $\curly B_G$
    is too restrictive to define topological Mackey functors,
    which will be valued in certain topological monoids,
    so we do not gain much from passing to $\curly B_G$.
\end{rem}

Mackey functors can be endowed with a symmetric monoidal product
$\boxprod\colon\Mack_G\times\Mack_G\to\Mack_G$,
called the box product, which is a biadditive functor;
see for example \cite[\S1]{Lewis81}.
A standard categorical construction uses the perspective
of \Cref{rmk:burnside-cat}, defining the box product
of Mackey functors $M_1$ and $M_2$ to be the $\Ab$-enriched
Day convolution (\cite{Day70}) on $\curly B_G$.

\begin{prop}
    \label{prop:unit-box-prod}
    The unit object of $\boxprod$ is the Burnside Mackey functor $A_G$
    of \Cref{ex:representable}.
\end{prop}

\begin{proof}
    See \cite[Definition 1.1]{Lewis81}.
\end{proof}

\begin{prop}
    \label{prop:boxprod-left-adj}
    For a Mackey functor $M$, $M\boxprod-$ is left adjoint
    to the internal hom functor $\ul\hom(M,-)$ defined as
    \begin{equation*}
	\ul{\hom}(M,N)(X) = \hom_{\Mack_G}(B_X\boxprod M,N).
    \end{equation*}
    In particular, $\Mack_G$ is a closed symmetric monoidal category.
\end{prop}

\begin{proof}
    See \cite[Theorem 2.15]{BGHL19}.
\end{proof}

Mackey functors also form an abelian category,
with kernels and cokernels defined objectwise;
thus one can do homological algebra with Mackey functors.
The following fact will be useful later, in \Cref{prop:box-L-is-sym-mon}:

\begin{prop}
    \label{prop:projective}
    The functors $B_X$ are all projective objects of $\Mack_G$;
    in particular $A_G$ is projective.
\end{prop}

\begin{proof}
    Let $f\colon M_1\to M_2$ be an epimorphism of Mackey functors,
    i.e., a levelwise surjective natural transformation,
    and let $g\colon B_X\to M_2$ be a morphism,
    which by the Yoneda lemma corresponds to some $b\in M_2(X)$.
    Surjectivity of $f_X\colon M_1(X)\to M_2(X)$ implies
    the existence of an $a\in M_1(X)$ which is mapped by $f_X$ to $b$,
    which in turn corresponds to a morphism $\widetilde g\colon B_X\to M_1$
    such that $f\circ \widetilde g = g$,
    meaning $\widetilde g$ lifts $g$ through $f$.
\end{proof}

\section{Topological Mackey functors}
\label{sec:top-mackey}

In the process of constructing an infinite loop space machine
that produces genuine $G$-spectra,
\cite[Theorem 6.10]{KMZ26} provides yet another definition of a Mackey functor:
a Mackey functor is a discrete grouplike $\NN\pre$-algebra.
Here, $\Npre$ is a monad
on the category of orbital presheaves,
or functors from $\curly O_G$ to topological spaces.
An algebra $\curly X$ over this monad is discrete if
each space $\curly X(G/H)$ is discrete,
and grouplike if each $\pi_0(\curly X(G/H))$ is a group
under the operation induced by
the commutative topological monoid structure of $\curly X(G/H)$,
which arises from the action of $\Npre$.
This description of Mackey functors lends itself to an easy generalization:

\begin{definition}[topological Mackey functor]
    \label{def:mackey-functor-Nprealg}
    A \vocab{topological Mackey functor} is a grouplike $\Npre$-algebra.
\end{definition}

We will show that the category of topological Mackey functors
admits a description in terms of the span category,
exactly analogous to \Cref{def:mackey-functor}.
To do this, we will use the following characterization of $\Npre$-algebras.

\begin{prop}
    \label{prop:kmz-6-5}
    An $\Npre$-algebra $\curly X$ is an orbital presheaf such that
    $\curly X(G/H)$ is a commutative topological monoid for all $H\le G$,
    equipped with monoid isomorphisms
    $c_g\colon\curly X(G/H)\to\curly X(G/gHg\inv)$ induced by $\curly X$
    and $W_HK$-equivariant maps $t^H_K\colon\curly X(G/K)\to\curly X(G/H)$
    for $K\le H$ (where the action of $W_HK$ on $\curly X(G/H)$ is trivial
    and the action on $\curly X(G/K)$ is via the presheaf structure),
    such that:
    \begin{enumerate}[(i)]
	\ii The map $t^H_K$ is a map of commutative monoids.
	\ii $c_g\circ c_h = c_{gh}$ and $t^{gHg\inv}_{gKg\inv}\circ c_g
	= c_g\circ t^H_K$.
	\ii For $J,K\le H$, the diagram below,
	whose vertical maps are contravariant maps of the presheaf,
	is commutative; $t^K_{J\cap xKx\inv}$ is shorthand for
	$t^K_{x\inv J x\cap K}\circ c_{x\inv}$
	and the products are taken over $x$ in $[J\backslash H/K]$.
	\begin{equation*}
	    \begin{tikzcd}[column sep=3.5em]
		\curly X(G/J)\arrow[rr,"t^H_J"]\arrow[d]
		&&\curly X(G/H)\arrow[d]\\
		\prod_{x}\curly X(G/J\cap xKx\inv)
		\arrow[r,"\prod t^K_{J\cap xKx\inv}"]
		&\prod_{x}\curly X(G/K)
		\arrow[r,"\mathrm{mult}"]
		&\curly X(G/K)
	    \end{tikzcd}
	\end{equation*}
	\ii For $K\le L\le H$, $t^H_K = t^H_L\circ t^L_K$,
	and similarly for inclusions of subconjugates.
\end{enumerate}
\end{prop}

\begin{proof}
    See \cite[Proposition 6.5]{KMZ26}.
\end{proof}

\begin{example}
    \label{ex:const-top-mf}
    \Cref{ex:constant-mackey-functor} generalizes easily
    to topological Mackey functors, with
    any grouplike commutative monoid in place of the abelian group $A$.
\end{example}

\begin{prop}
    \label{prop:tmf-span}
    Let $\TopCMon$ be the category of
    grouplike commutative topological monoids,
    with continuous homomorphisms as the morphisms.
    The category $\tMack_G$ of topological Mackey functors
    is equivalent to the category of
    product-preserving functors from $\Spn_G$ to $\TopCMon$.
\end{prop}

\begin{proof}
    Let $\curly X$ be a topological Mackey functor.
    For a finite $G$-set $X$ which decomposes into
    a disjoint union of orbits as $\coprod_{i=1}^n G/L_i$,
    set $M_{\curly X}(X) = \prod_{i=1}^n \curly X(G/L_i)$.
    To say what $M_{\curly X}$ does to a morphism
    $\varphi = (X\overset p\oot A\overset q\too Y)\in\hom_{\Spn_G}(X,Y)$,
    decompose
    \begin{equation*}
	A = \coprod_{i=1}^\ell G/H_i,\quad
	X = \coprod_{i=1}^m G/J_i,\quad
	Y = \coprod_{i=1}^n G/K_i
    \end{equation*}
    as unions of orbits.
    Define $p^*\colon M_{\curly X}(X)\to M_{\curly X}(A)$
    by sending $(x_1,\dots,x_m)\in\prod_{i=1}^m\curly X(G/J_i)$
    to the element of $M_{\curly X}(A)$ whose $i$th component is
    $\curly X(p_i)(x_{\sigma(i)})$, where $p_i$ is the restriction of
    $p$ to the orbit $G/H_i$; this restriction necessarily maps
    into an orbit of $X$, and $\sigma(i)$ is the index of this orbit.

    Observe that for any $G$-equivariant map of orbits
    $r\colon G/H\to G/K$, if $r(H) = a\inv K$, then for any $h\in H$,
    \begin{equation*}
	ha\inv K = r(hH) = r(H) = a\inv K\iff aha\inv K = K
    \end{equation*}
    implying $aha\inv \in K$, so $aHa\inv$ is a subgroup of $K$.
    Therefore, $r$ factors as the composition
    $G/H\to G/aHa\inv\to G/K$ given by
    $gH\mapsto gHa\inv\mapsto ga\inv K$.
    In light of this, define
    \begin{equation*}
	q_*\colon M_{\curly X}(A)\to M_{\curly X}(Y),\qquad
	q_*(x_1,\dots,x_\ell)
	= \sum_{i=1}^\ell t_{a_iH_ia_i\inv}^{K_{\tau(i)}}(c_{a_i}(x_i))
    \end{equation*}
    where $\tau(i)$ is the index such that
    $q$ sends the orbit $G/H_i$ to the orbit $G/K_{\tau(i)}$,
    $a_i$ is chosen as above so that $a_iH_ia_i\inv \le K_{\tau(i)}$,
    and each summand should be thought of as
    an $n$-tuple in $M_{\curly X}(Y)$ whose coordinates
    besides the $\tau(i)$-th coordinate are all zero.
    Then, define $M_{\curly X}(\varphi) = q_*p^*$.

    It is easy to see that both assignments of morphisms here
    are functorial, i.e., if $f$ and $g$ are composable
    maps of finite $G$-sets then
    \begin{equation*}
	(f\circ g)_* = f_*\circ g_*
	\text{ and }(f\circ g)^* = g^*\circ f^*,
    \end{equation*}
    and $(\id_X)_*$ and $(\id_X)^*$ are both the identity on $M_{\curly X}(X)$.
    To show that $M_{\curly X}$ is a functor on $\Spn_G$,
    we can see that the identity span
    gets sent to $(\id_X)^*(\id_X)_* = \id_{M_{\curly X}(X)}$,
    so it remains to prove that $M_{\curly X}$ respects
    compositions of spans, which follows from the Beck--Chevalley condition:
    for another span $(Y\overset r\oot B\overset s\too Z)$,
    if $\alpha\colon A\times_YB\to A$ and $\beta\colon A\times_YB\to B$
    are the maps associated to the pullback of $A\to Y\ot B$
    (in the category $\FinSet_G$), we want to prove
    $r^*q_* = \beta_*\alpha^*$.
    The pullback $A\times_YB$ decomposes as
    the disjoint union of pullbacks of the form
    $A_i\times_{Y}B_j = A_i\times_{Y_k}B_j$
    where $A_i$ and $B_j$ are two orbits of $A$ and $B$ respectively
    and $Y_k$ is the orbit for which $q(A_i)\subseteq Y_k$.
    The decomposition of $G$-maps in the preceding paragraph
    implies that, up to conjugation, the pullback square
    \begin{equation*}
	\begin{tikzcd}
	    A\times_YB\arrow[r,"\beta"]\arrow[d,"\alpha"]&B\arrow[d,"r"]\\
	    A\arrow[r,"q"]&Y
	\end{tikzcd}
    \end{equation*}
    splits into pullback squares of the form \eqref{eq:double-coset-pullback}.
    For such pullback squares, the diagram whose commutativity we need to show
    is exactly the diagram in \Cref{prop:kmz-6-5}(iii);
    this proves that $M_{\curly X}$ is a product-preserving functor on $\Spn_G$.

    Conversely, let $M\colon\Spn_G\to\TopCMon$ be a product-preserving functor.
    Define the orbital presheaf $\curly X_M$
    by $\curly X_M(G/H) = M(G/H)$ and, for a morphism
    $f\colon G/H\to G/K$ in the orbit category, let
    $\curly X_M(f) = M(\lambda_f)$, which makes $\curly X_M$
    into a contravariant functor.
    For subgroups $K\le H\le G$ and an element $g\in G$,
    define the transfer $t_K^H$ by $M(\rho_{\pi_K^H})$
    and $c_g\colon\curly X_M(G/K)\to\curly X_M(G/gKg\inv)$
    by $M(\rho_{a_{g,K}})$ where
    \begin{gather*}
	\pi_K^H\colon G/K\to G/H,\quad \pi_K^H(aK) = aH,\\
	a_{g,K}\colon G/K\to G/gKg\inv,\quad a_{g,K}(aK) = aKg\inv.
    \end{gather*}
    Items (i), (ii), and (iv) of \Cref{prop:kmz-6-5} are then easy to verify.
    The diagram in (iii) is a special case of the Beck--Chevalley condition
    applied to the pullback diagram \eqref{eq:double-coset-pullback},
    so it also commutes.
    Lastly, it remains to show that
    $t_K^H$ is $W_HK$-equivariant,
    where the $W_HK$-action on $\curly X_M(G/K)$ is induced by
    the $N_HK$-action $g\cdot x = c_g(x)$ for $x\in\curly X_M(G/K)$,
    noting that $gKg\inv = K$ and this conjugation is trivial when $g\in K$,
    and the analogous action of $W_HK$ on $\curly X_M(G/H)$
    is trivial because $N_HK$ is a subgroup of $H$.
    This follows from (ii).
    
    These constructions result in functors between $\tMack_G$
    and product-preserving functors from $\Spn_G$ to $\TopCMon$.
    For a topological Mackey functor $\curly X$ and an orbit $G/H$,
    \begin{equation*}
	\curly X_{M_{\curly X}}(G/H) = M_{\curly X}(G/H) = \curly X(G/H),
    \end{equation*}
    and since $G/H$ has only one orbit, the conjugation and transfer maps
    of $\curly X_{M_{\curly X}}$ are the same as those of $\curly X$,
    so in fact $\curly X = \curly X_{M_{\curly X}}$.
    Conversely, for a product-preserving functor $M$
    from $\Spn_G$ to $\TopCMon$ and a finite $G$-set $X$,
    $M_{\curly X_M}(X)$ is the product over the orbits $G/H_i$ of $X$
    of $\curly X_M(G/H_i) = M(G/H_i)$, which is $M(X)$
    because $M$ is product-preserving, and some computation
    shows that again $M = M_{\curly X_M}$.
    This proves the equivalence that we set out to show.
\end{proof}

Given this characterization,
one might try to define a box product on $\tMack_G$
via Day convolution, much like with $\Mack_G$.
In order to do this, we need a symmetric monoidal product on $\TopCMon$,
and this product should be compatible with the usual tensor product
on abelian groups as a subcategory of $\TopCMon$
(namely, the full subcategory of discrete objects),
so that the Day convolution product
restricts to the usual box product on classical Mackey functors.

The naive approach to making $\TopCMon$ symmetric monoidal
is therefore to define, for $A,B\in\TopCMon$, the product $A\tensor B$
either by requiring any continuous bilinear map on $A\times B$
to continuously factor through it or by topologizing
the tensor product of $A$ and $B$ as commutative monoids.
In either case, there is no obvious unit object:
the unit for the tensor product of commutative monoids is $\NN$,
which is not grouplike, and $\ZZ$ is also not the unit
because for any $A\in\TopCMon$
and $a\tensor n\in A\tensor\ZZ$, the element $a\tensor(-n)$
is an inverse, so that $A\tensor\ZZ$ is always a group;
the existence of non-group objects of $\TopCMon$,
such as $([0,\infty), +)$, thus precludes $\ZZ$ from being the unit.

Therefore, we do not have an obvious way to make $\tMack_G$
into a symmetric monoidal category. We will work instead
with an algebraic model of topological Mackey functors, namely
the simplicial Mackey functors.

\section{Simplicial Mackey functors}
\label{sec:simp-mackey}

From this section onwards, assume all topological spaces
are compactly generated and that all constructions on spaces
are carried out in the category of compactly generated spaces;
this will be important to ensure that
geometric realization of simplicial sets
is a product-preserving functor.

\begin{definition}[Simplicial Mackey functor]
    \label{def:simplicial-mackey-functor}
    For a finite group $G$, a \vocab{simplicial Mackey functor} is
    a simplicial object in the category of Mackey functors,
    or, equivalently, a product-preserving functor
    from $\Spn_G$ to the category $\simp\Ab$ of simplicial abelian groups.
    The category of simplicial Mackey functors will be denoted $\sMack_G$.
\end{definition}

Recall that, for a simplicial set $K$, its geometric realization is
\begin{equation*}
    \abs K = \paren*{\coprod_{n=0}^\infty K_n\times \Delta^n}/{\sim}
\end{equation*}
where $\Delta^n = \{(x_0,\dots,x_n)\in\RR^{n+1}
: 0\le x_i\le 1,\;x_0+\cdots+x_n=1\}$ is the $n$-simplex
and $\sim$ is generated by the face and degeneracy maps of $K$.
For a topological space $X$, its singular complex
is the simplicial set $\Sing X$ with
\begin{equation*}
    (\Sing X)_n = \hom_{\Top}(\Delta^n, X)
\end{equation*}
and face and degeneracy maps given by the coface and codegeneracy maps
between topological simplices.
Then, $\abs-$ is left adjoint to $\Sing$,
and the unit and counit maps of this adjunction
are weak equivalences, as shown in \cite[Theorem I.11.4]{GJ99}.

For a topological Mackey functor $M$ and a finite $G$-set $X$,
the simplicial set $\Sing(M(X))$ has a simplicial commutative monoid
structure, with the commutative monoid operation on $\Sing(M(X))_n$
given by summing two maps
$\sigma_1,\sigma_2\colon\Delta^n\to M(X)$ pointwise, i.e.,
\begin{equation*}
    (\sigma_1+\sigma_2)(x) = \sigma_1(x) + \sigma_2(x)
\end{equation*}
for all $x\in\Delta^n$; the face and degeneracy maps
are then monoid homomorphisms.
Taking the group completion at each degree
then produces a simplicial abelian group
whose group at degree $n$ is $\Sing(M(X))_n\gp$
for each finite $G$-set $X$; these fit together to form
a simplicial Mackey functor $\Sgp M$,
noting that $\Sgp M$ is a product-preserving functor
because both $\Sing$ and group completion preserve products.

In the other direction, for a simplicial Mackey functor $A$
and a finite $G$-set $X$, the geometric realization $\abs{A(X)}$
is a topological abelian group because
realization commutes with finite products.
Topological abelian groups are automatically grouplike,
and geometric realization being product-preserving means
we can produce a topological Mackey functor $\abs A$ from $A$
defined as $\abs A(X) = \abs{A(X)}$.

These two operations produce functors $\Sgp$ and $\abs{-}$ from
topological Mackey functors to simplicial Mackey functors
and vice versa; the goal of \Cref{thm:smack-tmack-relation}
and \Cref{coro:htpy-cat-eq} is to show how they are related.


\begin{lemma}
    \label{lem:gp-completion-simp-monoid}
    For a grouplike simplicial commutative monoid $C$,
    the canonical map $C\to C\gp$ is a weak equivalence
    of the underlying simplicial sets,
    where $C\gp$ is the simplicial abelian group
    given by group-completing each monoid comprising $C$.
\end{lemma}

\begin{proof}
    The degreewise group completion is equivalent to
    the group completion $\eta_C\colon C\to\Omega((BC)^{\text{fib}})$,
    as in \cite[(2.1)]{SSV16}.
    This is a weak equivalence of simplicial sets by
    \cite[Lemma 2.3]{BGHL19} because $C$ is grouplike,
    and similarly $\eta_{C\gp}\colon C\gp \to\Omega((BC\gp)^\text{fib})$
    is also a weak equivalence of simplicial sets.
    By \cite[Proposition~2.6]{SSV16}, the map
    $BC\to BC\gp$ is a weak equivalence of simplicial sets. This results in
    the horizontal maps and the right vertical map
    of the square below being weak equivalences,
    so the left vertical map, the canonical map $C\to C\gp$,
    is a weak equivalence.
    \begin{equation*}
        \begin{tikzcd}
	    C \arrow[r,"\eta_C"]\arrow[d] & \Omega((BC)^{\text{fib}})
	    \arrow[d]\\
	    C\gp \arrow[r,"\eta_{C\gp}"] & \Omega((BC\gp)^\text{fib})
        \end{tikzcd}
    \end{equation*}
\end{proof}

\begin{theorem}
    \label{thm:smack-tmack-relation}
    For any topological Mackey functor $M$,
    there are natural weak equivalences of topological commutative monoids
    \begin{equation*}
	M(X)\ot \abs{\Sing(M(X))} \to \abs{\Sgp M(X)}
    \end{equation*}
    and for any simplicial Mackey functor $A$,
    there is a natural weak equivalence of simplicial abelian groups
    \begin{equation*}
	A(X) \to \Sgp\abs{A}(X),
    \end{equation*}
    for all finite $G$-sets $X$.
\end{theorem}

\begin{proof}
    The weak equivalences $\abs{\Sing(M(X))}\to M(X)$
    and $A(X)\to \Sgp\abs A(X)$ arise from the
    counit and unit, respectively, of the adjunction
    of $\abs-$ and $\Sing$; these maps are weak equivalences,
    noting that the underlying simplicial set
    of the simplicial abelian group $A(X)$ is a Kan complex by
    \cite[Theorem 17.1]{May67}.
    The third weak equivalence
    $\abs{S(M(X))} \to \abs{\Sgp(M(X))}$
    follows from \Cref{lem:gp-completion-simp-monoid}
    and weak equivalences being preserved by geometric realization.
\end{proof}

\begin{rem}
    Since the geometric realization of a simplicial abelian group
    is a topological abelian group, \Cref{thm:smack-tmack-relation}
    implies that each topological Mackey functor
    is weakly equivalent to a topological Mackey functor
    valued in topological abelian groups.
\end{rem}

\begin{corollary}
    \label{coro:htpy-cat-eq}
    Let $\hsMack_G$ be the homotopy category of simplicial Mackey functors
    and let $\htMack_G$ be the category of
    topological Mackey functors localized at
    the objectwise weak homotopy equivalences.
    The functors $M\mapsto \Sgp M$ from $\tMack_G$ to $\sMack_G$
    and $A\mapsto \abs A$ from $\sMack_G$ to $\tMack_G$
    descend to equivalences of
    the categories $\hsMack_G$ and $\htMack_G$.
\end{corollary}

\begin{proof}
    Observe that $\Sgp$ and $\abs-$ both preserve weak equivalences.
    In order for these functors to be equivalences
    of $\htMack_G$ and $\hsMack_G$, we need the functors
    $M\mapsto\abs{\Sgp M}$ and $A\mapsto \Sgp\abs A$
    to be naturally isomorphic to the identity functor on
    $\htMack_G$ and $\hsMack_G$ respectively.
    This follows from the naturality of the weak equivalences
    in \Cref{thm:smack-tmack-relation}.
\end{proof}

\begin{example}
    \label{ex:embedding-of-classical}
    Let $D\colon\Mack_G\to\tMack_G$ be the inclusion of
    classical Mackey functors as discrete topological Mackey functors
    and let $\ul\bullet\colon\Mack_G\to\sMack_G$ be the inclusion of
    classical Mackey functors as constant simplicial Mackey functors,
    i.e., a Mackey functor $M$ is sent to
    the simplicial Mackey functor whose Mackey functor at each degree is $M$
    and whose face and degeneracy maps are all the identity.
    There are natural isomorphisms
    \begin{equation*}
	\Sgp(DM) \cong \ul M,\qquad \abs{\ul M}\cong DM,
    \end{equation*}
    where the former isomorphism is because there is
    one map from $\Delta^n$ to $DM(X)$ for each point of $DM(X)$,
    that being the constant map valued at that point.
    To show the latter isomorphism, recall that
    the geometric realization of $\ul M$ at $X\in\FinSet_G$
    is formed from $\coprod_{n\ge0} M(X)\times \Delta^n$
    by identifying $(f^*(x),t)$ with $(x,f_*(t))$,
    where $f\colon [m]\to [n]$ is a morphism in the simplex category
    and $t$ belongs to $\Delta^m$.
    Since the face and degeneracy maps are all the identity,
    $f^*(x) = x$, so by taking $n=0$ we get that
    $(x,t)\in M(X)\times \Delta^m$
    is identified with $(x,0)\in M(X)\times \Delta^0$
    for all $t\in\Delta^m$. Thus,
    $\abs{\ul M(X)}$ is in bijection with $M(X)$
    and is discrete in the quotient topology.
\end{example}

One particularly useful result of this comparison
is that we can take advantage of the Dold--Kan correspondence,
which states that, for any abelian category $\curly A$,
there is an equivalence between the simplicial objects of $\curly A$,
$\simp\curly A$,
and the connective chain complexes of objects in $\curly A$,
$\Ch_{\ge0}(\curly A)$;
we give a brief recap based on \cite[\S{}III.2]{GJ99}.
One direction of this equivalence is the normalized chain complex functor
$N\colon\simp\curly A\to\Ch_{\ge0}(\curly A)$,
which for an object $A$ of $s\curly A$ is defined by
\begin{equation*}
    (NA)_n = \bigcap_{i=0}^{n-1} \ker d_i^n,
\end{equation*}
the intersection\footnote{
    For $A\in\curly A$ and monomorphisms $B\to A$ and $C\to A$,
    the intersection $B\cap C$ is defined to be the pullback
    $B\times_AC$ with respect to these monomorphisms.
}
of the kernels of all but the $n$th face maps, with differential
\begin{equation*}
    \partial_n = d^n_n|_{(NA)_n}\colon (NA)_n\to (NA)_{n-1}
\end{equation*}
given by the remaining face map. Note that
\begin{equation*}
    d_j^{n-1}\circ d_n^n = d_{n-1}^{n-1}\circ d_j^n = 0
\end{equation*}
on $(NA)_n$ for $j=0,\dots,n-1$, so
$\partial_n((NA)_n)\subseteq(NA)_{n-1}\cap\ker d_{n-1}^{n-1}$,
implying that $\partial_n$ is well-defined and makes $NA$ into a chain complex.
In the case where $\curly A = \Ab$,
the Dold--Kan equivalence turns homotopy groups
into homology groups: for a simplicial abelian group $A$,
the homotopy groups $\pi_n(A)$ of the underlying simplicial set
are equal to $H_n(NA)$.

\begin{corollary}
    \label{coro:htmack-equiv-derived-mack-G}
    The category $\htMack_G$
    is equivalent to $D_{\ge0}(\Mack_G)$,
    the connective derived category of Mackey functors,
    namely $\Ch_{\ge0}(\Mack_G)$ localized at quasi-isomorphisms.
\end{corollary}

\begin{proof}
    \Cref{coro:htpy-cat-eq} says that $\htMack_G$ and $\hsMack_G$
    are equivalent categories, and the Dold--Kan correspondence
    tells us $\hsMack_G$ is equivalent to $D_{\ge0}(\Mack_G)$.
\end{proof}

Since the kernel and intersection are defined objectwise on Mackey functors,
the Dold--Kan correspondence tells us that
for a simplicial Mackey functor $M$,
$(NM)_*$ is the chain complex of Mackey functors such that
for a finite $G$-set $X$, $(NM)_*(X) = N(M(X))_*$.
That is, $NM$ can be thought of as either the result of
the normalized chain complex functor on $\sMack_G$ applied to $M$,
or as $M\colon\Spn_G\to\sAb$ composed with
the normalized chain complex functor on $\sAb$.
This means that
\begin{equation}
    \label{eq:htpy-gp-prop-2nd-iso}
    H_n(NM)(X) \cong H_n(N(M(X)))\cong\pi_n(M(X),0).
\end{equation}

For a topological or simplicial Mackey functor $M$,
the homotopy groups at a given finite $G$-set $X$ are all abelian groups:
in the former case, $M(X)$ is a grouplike commutative topological monoid,
so this follows from grouplikeness for $\pi_0$
and from the Eckmann--Hilton argument for $\pi_1$,
and in the latter case, $M(X)$ is a simplicial abelian group,
so this follows from the Dold--Kan correspondence,
as the homotopy groups manifest as the homology groups of a chain complex.
Also, the homotopy group functors are product-preserving,
so the composite functor
\begin{equation*}
    \pi_n\circ M\colon\Spn_G\to\Ab,
\end{equation*}
which we will denote by $\pimack_n(M)$, is product-preserving,
making it a Mackey functor.

\begin{prop}
    \label{prop:homotopy-gps}
    For a topological Mackey functor $M$, there are isomorphisms
    \begin{equation*}
	\pimack_n(M)\cong\pimack_n(\Sgp M)\cong H_n(N(\Sgp M)).
    \end{equation*}
\end{prop}

\begin{proof}
    Since $M$ and $\abs{\Sgp M}$ are levelwise weakly homotopy equivalent
    and $\Sgp M(X)$, being fibrant in the group-completion model structure
    of \cite{SSV16}, is fibrant as a simplicial set (i.e., is a Kan complex)
    for every $X\in\FinSet_G$,
    \begin{equation*}
	\pimack_n(M) \cong \pimack_n(\abs{\Sgp M})
	\cong \pimack_n(\Sgp M).
    \end{equation*}
    This proves the first isomorphism in the proposition.
    The second isomorphism was shown above in
    \eqref{eq:htpy-gp-prop-2nd-iso}.
\end{proof}

\begin{example}
    \label{ex:eilenberg-maclane-topological-mackey-functor}
    For a classical Mackey functor $A$,
    let $A[n]\in\Ch_{\ge0}(\Mack_G)$ be the object
    which is equal to $A$ in degree $n$ and zero elsewhere.
    The corresponding topological Mackey functor $\ul K(A,n)$,
    namely the geometric realization of
    the inverse Dold--Kan functor applied to $A[n]$,
    is an Eilenberg--Mac Lane topological Mackey functor:
    its homotopy Mackey functors are all trivial except at degree $n$,
    where $\pimack_n(\ul K(A,n)) = A$.
\end{example}

\texorpdfstring{\section{A symmetric monoidal product on $\htMack_G$}}{}
\label{sec:box}
We will now use the algebraic model of simplicial Mackey functors
to construct a symmetric monoidal product on $\htMack_G$.
To start with, let us recall the box product of simplicial Mackey functors,
as described in \cite[Definition 4.7]{BGHL19}.

\begin{definition}[Box product on $\sMack_G$]
    \label{def:box-prod-simplicial}
    There is a symmetric monoidal product $\boxprod$ on $\sMack_G$
    defined by
    \begin{equation*}
	(A\boxprod B)_n = A_n\boxprod B_n
    \end{equation*}
    for $A,B\in\sMack_G$,
    with face and degeneracy maps given by the box products
    of the corresponding maps in $A$ and $B$;
    the unit object of this product is
    the constant Burnside $G$-Mackey functor $\ul A_G$.
\end{definition}

\begin{definition}[derived box product]
    \label{def:derived-box}
    Define the \vocab{derived box product} on $\hsMack_G$ by
    \begin{equation*}
	M_1\boxL M_2 = QM_1\boxprod QM_2
    \end{equation*}
    where $Q$ is a functorial choice of cofibrant replacement
    with respect to the model structure on $\sMack_G$ defined in
    \cite[Theorem 4.1]{BGHL19}, namely the structure
    induced by the usual model structure on $\Ch_{\ge0}(\Mack_G)$.
\end{definition}

This definition is motivated by the observation that
the box product of $\sMack_G$ behaves well with cofibrant objects,
as in the following proposition.
\begin{prop}
    \label{prop:BGHL-4-8}
    For $P$ a cofibrant simplicial Mackey functor,
    the functor $P\boxprod -$ preserves weak equivalences
    and cofibrant objects.
\end{prop}

\begin{proof}
    See \cite[Proposition 4.8]{BGHL19}.
\end{proof}

Note that this means $\boxL$ is well-defined on the homotopy category
and independent of the choice of cofibrant replacement $Q$.

\begin{prop}
    \label{prop:box-L-is-sym-mon}
    $\hsMack_G$ equipped with the product $\boxL$
    is symmetric monoidal with unit being
    the constant simplicial Mackey functor $\ul A_G$.
\end{prop}

\begin{proof}
    Recall that $\ul A_G$ is cofibrant
    because $A_G$ is projective by \Cref{prop:projective}
    and cofibrant objects in this model structure
    are the levelwise projective ones (\cite[Proposition 4.4]{BGHL19}).
    Since box products of cofibrant objects are cofibrant
    by \Cref{prop:BGHL-4-8},
    the subcategory of cofibrant objects of $\sMack_G$
    inherits a symmetric monoidal product $\boxprod$
    with unit $\ul A_G$. This product is compatible with weak equivalences,
    again by \Cref{prop:BGHL-4-8}, so it descends to
    the localization of the subcategory at the weak equivalences.
    On the other hand, since each object of $\sMack_G$
    has a cofibrant replacement, the localization
    is equivalent to $\hsMack_G$, so $\boxprod$ induces
    a product $\boxL$ on $\hsMack_G$.
\end{proof}

\begin{definition}[Homotopy box product]
    \label{def:htpy-box-prod}
    The equivalence in \Cref{coro:htpy-cat-eq} lets us transfer $\boxL$
    to $\htMack_G$: define
    \begin{equation*}
	\boxtimes\colon\htMack_G\times\htMack_G\to\htMack_G,\quad
	M_1\boxtimes M_2 = \abs{\Sgp M_1\boxL \Sgp M_2}.
    \end{equation*}
    This makes $\htMack_G$ into a symmetric monoidal category
    whose unit is $DA_G$, since $DA_G$ and $\ul A_G$ correspond to each other
    by \Cref{ex:embedding-of-classical}.
\end{definition}

This gives a symmetric monoidal product on $\htMack_G$
whose unit is what we should expect it to be.

\begin{theorem}
    \label{thm:pin-boxprod-discrete}
    For Mackey functors $M_1$ and $M_2$, $\pimack_n(DM_1\boxtimes DM_2)$
    is isomorphic to the $n$th left derived functor
    of $M_1\boxprod -\colon\Mack_G\to\Mack_G$,
    evaluated at $M_2$. In particular,
    \begin{equation*}
	\pimack_0(DM_1\boxtimes DM_2)\cong M_1\boxprod M_2.
    \end{equation*}
\end{theorem}

\begin{proof}
    Write $\boxprod$ for the symmetric monoidal product on $\Ch_{\ge0}(\Mack_G)$
    obtained by transferring the simplicial box product via Dold--Kan.
    Then, $DM_1\boxtimes DM_2$ corresponds to the product of
    cofibrant replacements of $M_1$ and $M_2$ in $\Ch_{\ge0}(\Mack_G)$,
    which are projective resolutions.
    By \Cref{prop:BGHL-4-8}, $QM_1\boxprod QM_2$ is weakly equivalent
    to $M_1\boxprod QM_2$, and then $H_n(M_1\boxprod QM_2)$
    is the value at $M_2$ of the $n$th left derived functor of $M_1\boxprod -$.
\end{proof}

\begin{example}
    \label{ex:G-triv}
    When $G$ is trivial, $\Mack_G = \Ab$ and the classical box product
    is the tensor product of abelian groups. The above theorem says
    \begin{equation*}
	\pimack_n(DM_1\boxtimes DM_2)\cong \tor_n^{\ZZ}(M_1,M_2).
    \end{equation*}
    It is possible for this to be nontrivial
    for $n = 1$; for example,
    \begin{equation*}
	\tor_1^\ZZ(\ZZ/m\ZZ,\ZZ/m\ZZ) = \ZZ/m\ZZ,
    \end{equation*}
    for any integer $m\ge 2$,
    so $D(\ZZ/m\ZZ)\boxtimes D(\ZZ/m\ZZ)$ is not
    weakly equivalent to a discrete topological Mackey functor
    (discrete abelian group).
    This implies
    the inclusion of $\Mack_G$ into $\htMack_G$ is not strong monoidal.
\end{example}

%

\begin{rem}
    One might try to construct a product on
    $\tMack_G$ by defining $M_1\boxplus M_2
    = \abs{\Sgp M_1\boxprod \Sgp M_2}$,
    with the goal to make this product
    compatible with the box product of Mackey functors, i.e.,
    \begin{equation*}
	DM_1\boxplus DM_2 = D(M_1\boxprod M_2)
    \end{equation*}
    for Mackey functors $M_1$ and $M_2$.
    However, this is not a symmetric monoidal product
    because a topological Mackey functor is not necessarily
    isomorphic to the realization of its simplicial counterpart.
    This causes problems with the unit object:
    one might hope that $DA_G$ is again the unit, as it is for $\htMack_G$,
    but $M\boxplus DA_G \cong \abs{\Sgp M}$,
    so in order for $DA_G$ to be a unit for $\boxplus$,
    $M$ and $\abs{\Sgp M}$ must be isomorphic.
    This is false in general, as the latter is
    valued in topological abelian groups,
    while there exist grouplike commutative topological monoids
    which are not groups, such as $([0,\infty),+)$.
\end{rem}

\begin{quest}
    For any $G$-operad $\curly C$, \cite{KMZ26}
    defines a corresponding monad $\CC\pre$ on orbital presheaves,
    with $\Npre$ corresponding to the terminal $G$-operad $\curly N$.
    In the case that $\curly C$ is an $E_\infty$ operad,
    they define the infinite loop space machine $\Epre$
    as a functor which produces $G$-spectra from $\CC\pre$-algebras,
    which descends to a functor on the homotopy category
    of $\CC\pre$-algebras (\cite[Theorem 0.5]{KMZ26}).
    The operad morphism $\curly C\to\curly N$
    induces a monad morphism $\CC\pre\to\Npre$, which
    allows us to treat $\Npre$-algebras as $\CC\pre$-algebras
    by pulling back the $\Npre$-algebra structure.
    Importantly, this means that
    $\Epre$ descends to a well-defined functor on $\htMack_G$.

    We ask whether $\Epre$ is lax monoidal with respect to $\boxtimes$.
    Certainly, $\Epre$ cannot be strong monoidal because
    the unit $DA_G$ of $\htMack_G$ has
    \begin{equation*}
	\pimack_*(\Epre DA_G) \cong \pimack_*(DA_G) = \begin{cases}
	    A_G & \text{if }*=0\\
	    0 & \text{if }*>0
	\end{cases}
    \end{equation*}
    by \cite[Theorems 6.11, 6.14]{KMZ26},
    while the unit object of $G$-spectra with respect to the smash product
    is the equivariant sphere spectrum, which always has
    nontrivial higher homotopy groups.
\end{quest}


\section*{Acknowledgements}

I would like to thank Peter May for his mentorship
and the incredible amount of effort
he puts in to organizing the UChicago REU and making it run smoothly.
Peter is always very available and easy to talk to, and
it is always fun to listen to his mathematical wisdom and
his numerous stories about events that happened before our parents were born.
I would also like to thank my other mentor, Ajay Srinivasan,
for many engaging discussions about algebraic topology.
Ajay likes to talk about where ideas come from
both mathematically and historically,
which was interesting and instructive to hear about.

\bibliographystyle{amsalpha}
\bibliography{references}

\end{document}